\documentclass[12pt,reqno]{amsart} 

\usepackage{mathrsfs,amsfonts,amsthm,amsmath,amssymb,thmtools} 
\usepackage[dvipsnames]{xcolor} 

\usepackage{enumitem}                
\usepackage{lineno}                 

\usepackage[numbers,sort&compress]{natbib}  

\usepackage{graphics}
\usepackage{graphicx}   
\graphicspath{{images/}} 
\usepackage{subfig}     
\usepackage{rotating}

\usepackage[hyperindex, pdfencoding = auto, psdextra, bookmarksdepth = 4]{hyperref}  
\hypersetup{
    bookmarksopen      = true,
    bookmarksopenlevel = 1,
    bookmarksnumbered  = true,
    pdftitle    = {},
    pdfauthor   = {},
    linktoc     = page,
    anchorcolor = green,
    colorlinks  = true,        
    linkcolor   = black,
    citecolor   = blue,
    filecolor   = blue,
    urlcolor    = magenta,
}

\usepackage[capitalise, noabbrev, nameinlink]{cleveref}    

\theoremstyle{plain}

\newtheorem{theorem}{Theorem}[section]
\newtheorem{lemma}[theorem]{Lemma}

\theoremstyle{definition}   

\makeatletter
    \def\subsection{\@startsection{subsection}{2}%
    \z@{.5\linespacing\@plus.7\linespacing}{.3\linespacing}%
    {\normalfont\bfseries}}
\makeatother 

\makeatletter                                         
    \newcommand{\LeftEqNo}{\let\veqno\@@leqno}        
\makeatother

\numberwithin{equation}{section}                      

\begin{document}

\

\vspace{-2cm}

\title[Tensor products of maximal injective subalgebras]
{Tensor products of maximal injective subalgebras in separable type $\mathrm{II}_1$ factors}

\author{Lu Cui}
\address{Lu Cui, College of Science, China University of Petroleum (East China), Qingdao, 266580, China}
\email{nilu@upc.edu.cn}

\author{Minghui Ma}
\address{Minghui Ma, School of Mathematical Sciences, Dalian University of Technology, Dalian, 116024, China}
\email{minghuima@dlut.edu.cn}


\makeatletter
\@namedef{subjclassname@2020}{%
  \textup{2020} Mathematics Subject Classification}
\makeatother


\begin{abstract}
Let $\mathcal M_j$ be a separable type $\mathrm{II}_1$ factor and let $\mathcal N_j\subseteq\mathcal M_j$ be a maximal injective von Neumann subalgebra for $j=1,2$.
We show that the von Neumann algebra tensor product $\mathcal N_1\otimes\mathcal N_2$ is maximal injective in $\mathcal M_1\otimes\mathcal M_2$.
This answers a problem of Popa for separable type $\mathrm{II}_1$ factors.
\end{abstract}

\maketitle

\section{Introduction}

An injective von Neumann subalgebra is \emph{maximal injective} if it is not properly contained in any other injective von Neumann subalgebra of the containing algebra.
In 1983, Popa proved that generator masas in free group factors are maximal injective and asked whether the tensor product of maximal injective subalgebras of two type $\mathrm{II}_1$ factors is maximal injective in the tensor product factor \cite[Problem~4.5(1)]{Popa-83}.
This question also appears as Problem~S.9 in Peterson's list \cite{Peterson}.

The first partial answer was obtained by Ge \cite{Ge-95,Ge-96} when one tensors a maximal injective inclusion with the hyperfinite type $\mathrm{II}_1$ factor.
Ge and Kadison extended this to arbitrary injective factors using their splitting theorem \cite[Theorems~A and~H]{GK-96}.
Later, Str\u{a}til\u{a} and Zsid\'o \cite[Theorem~6.7]{SZ-99} showed that tensoring a maximal injective inclusion with an arbitrary injective von Neumann algebra preserves maximal injectivity, provided that the larger algebra in the inclusion has separable predual.
Shen \cite[Theorem~4.1]{Shen-06} proved maximal injectivity for finite and countably infinite tensor products of generator masas in free group factors, including examples in McDuff factors.
Fang \cite[Theorem~4.1]{Fang-07} proved the tensor-product theorem when one maximal injective subalgebra has atomic center and the corresponding larger algebra has separable predual.
Cameron, Fang, Ravichandran, and White \cite[Theorem~2.8]{CFRW-10} established a tensor-product theorem for type $\mathrm{I}$ maximal injective subalgebras under an asymptotic orthogonality assumption.
Gao \cite[Corollary~2.7]{Gao-10} proved maximal injectivity for countably infinite tensor products mixing generator and radial masas in free group factors.
In this paper, we answer Popa's question \cite[Problem~4.5(1)]{Popa-83} affirmatively for separable type $\mathrm{II}_1$ factors.

\begin{theorem}\label{thm maximal-injective}
Let $\mathcal M_j$ be a separable type $\mathrm{II}_1$ factor and let $\mathcal N_j\subseteq\mathcal M_j$ be a maximal injective von Neumann subalgebra for $j=1,2$.
Then $\mathcal N_1\otimes\mathcal N_2$ is maximal injective in $\mathcal M_1\otimes\mathcal M_2$.
\end{theorem}

\section{Proof of the main theorem}

Let $(\mathcal M,\tau)$ be a type $\mathrm{II}_1$ factor.
For a von Neumann subalgebra $\mathcal A\subseteq\mathcal M$, its \emph{quasi-normalizer} $QN_{\mathcal M}(\mathcal A)$ (see \cite[Definitions~4.8--4.9]{Popa-99} and \cite[Section~2.3]{MV-14}) consists of those operators $x\in\mathcal M$ for which there are operators $x_1,x_2,\ldots,x_n\in\mathcal M$ satisfying
\begin{equation*}
	\mathcal Ax\subseteq\sum_{j=1}^nx_j\mathcal A,
	\qquad
	x\mathcal A\subseteq\sum_{j=1}^n\mathcal Ax_j.
\end{equation*}
It is a unital $*$-algebra.
The inclusion is \emph{quasi-regular} if $QN_{\mathcal M}(\mathcal A)''=\mathcal M$.

A closed $\mathcal A$-$\mathcal A$ subbimodule of $L^2(\mathcal M)$ is \emph{finitely generated on the right} if it is isomorphic as a right module to a submodule of $L^2(\mathcal A)^n$ for some integer $n\geqslant1$; left finite generation is defined analogously.
A bimodule is \emph{bifinite} if it is finitely generated on both sides.
We use the standard module description in \cite[Proposition~2.1.2 and Lemma~2.1.4]{JS-97}.
When $\mathcal A$ is abelian, every bifinite subbimodule of $L^2(\mathcal M)$ is contained in $L^2(QN_{\mathcal M}(\mathcal A)'')$ by \cite[Lemma~2.4(2)--(3)]{MV-14}.

Let $L$ and $R$ denote left and right multiplication on $L^2(\mathcal M)$, respectively, and let $e_{\mathcal A}$ be the orthogonal projection onto $L^2(\mathcal A)$.
By \cite[Proposition~3.1.2(iii)]{JS-97}, the basic construction satisfies
\begin{equation*}
    \langle\mathcal M,e_{\mathcal A}\rangle=R(\mathcal A)'.
\end{equation*}
A projection in $L(\mathcal A)'\cap\langle\mathcal M,e_{\mathcal A}\rangle$ commutes with both actions of $\mathcal A$, and hence its range is an $\mathcal A$-$\mathcal A$ subbimodule.

We first obtain approximations of the coefficients of a completely positive map that preserves a subalgebra.

\begin{lemma}\label[lemma]{lem averaging}
Let $\mathcal M$ be a separable type $\mathrm{II}_1$ factor acting on $\mathcal H=L^2(\mathcal M)$ and let $\mathcal N\subseteq\mathcal M$ be a von Neumann subalgebra such that $\mathcal A:=Z(\mathcal N)=\mathcal N'\cap\mathcal M$.
Suppose that $\{a_n\}_{n=1}^\infty$ is a sequence of operators in $\mathcal M$ such that
\begin{equation*}
	\sum_{n=1}^\infty a_n^*a_n=\sum_{n=1}^\infty a_na_n^*=1
\end{equation*}
in the strong-operator topology and the map
\begin{equation*}
	\Phi(x)=\sum_{n=1}^\infty a_n^*xa_n\qquad (x\in\mathcal B(\mathcal H))
\end{equation*}
preserves $\mathcal N$.
Then there are increasing orthogonal projections $E_k$ onto $\mathcal A$-$\mathcal A$ subbimodules of $L^2(\mathcal M)$, finitely generated on the right, such that $E_ka_n^*\to a_n^*$ in $L^2$ as $k\to\infty$ for every $n\geqslant 1$.
\end{lemma}

\begin{proof}
The canonical trace $\operatorname{Tr}$ on $\mathcal P=\langle\mathcal M,e_{\mathcal A}\rangle$ satisfies
\begin{equation*}
	\operatorname{Tr}(xe_{\mathcal A}y)=\tau(xy)\qquad (x,y\in\mathcal M).
\end{equation*}
Let $U_v=L(v)R(v)^*$ for every unitary $v\in\mathcal U(\mathcal N)$.
Then $L^2(\mathcal N'\cap\mathcal M)=L^2(\mathcal A)$ is the common fixed-vector space of the representation $v\mapsto U_v$.
By \cite[Theorem~8.32]{EFHN-15}, applied to the diagonal representation on $\mathcal H^{\oplus m}$ for every $m\geqslant1$, we have
\begin{equation*}
    e_{\mathcal A}\in
    \overline{\operatorname{conv}}^{\,\mathrm{SOT}}
    \{U_v\colon v\in\mathcal U(\mathcal N)\}.
\end{equation*}
For every $v\in\mathcal U(\mathcal N)$, we have
\begin{equation*}
    \Phi(U_v)=L(\Phi(v))R(v)^*.
\end{equation*}
Since $\Phi(v)\in\mathcal N$, this operator commutes with $L(\mathcal A)$.
Passing to the strong-operator limit, we obtain
\begin{equation*}
    \Phi(e_{\mathcal A})
    =\sum_{n=1}^\infty a_n^*e_{\mathcal A}a_n
    \in L(\mathcal A)'\cap\mathcal P.
\end{equation*}
Let $T=\Phi(e_{\mathcal A})$.
Then $0\leqslant T\leqslant 1$.
Since $\mathcal A$ is abelian and $\mathcal P=R(\mathcal A)'$, it is clear that $Z(\mathcal P)=R(\mathcal A)$.
Moreover, $R(p)$ is central in $\mathcal P$ for every projection $p\in\mathcal A$.
By $e_{\mathcal A}R(p)=pe_{\mathcal A}$ and normality of the trace, we obtain
\begin{equation*}
    \operatorname{Tr}(TR(p))
    =\sum_{n=1}^\infty
      \operatorname{Tr}(a_n^*e_{\mathcal A}a_nR(p))
    =\sum_{n=1}^\infty\tau(pa_na_n^*)
    =\tau(p).
\end{equation*}
Let $E_k=\chi_{[1/k,1]}(T)$ for $k\geqslant1$.
Then $E_k\in L(\mathcal A)'\cap\mathcal P$ and $E_k\leqslant kT$.
In particular, $E_k\mathcal H$ is an $\mathcal A$-$\mathcal A$ subbimodule.
Moreover, for every projection $p\in\mathcal A$, we have
\begin{equation*}
    \operatorname{Tr}(E_kR(p))
    \leqslant k\tau(p)
    =k\operatorname{Tr}(e_{\mathcal A}R(p)).
\end{equation*}
Since $Z(\mathcal P)=R(\mathcal A)$, projection comparison in $M_k(\mathcal P)$ gives
\begin{equation*}
	\operatorname{diag}(E_k,0,\ldots,0)\precsim\operatorname{diag}(e_{\mathcal A},\ldots,e_{\mathcal A}).
\end{equation*}
Consequently, $E_k\mathcal H$ is isomorphic as a right $\mathcal A$-module to a submodule of $L^2(\mathcal A)^k$, and hence is finitely generated on the right.
Let $E$ be the range projection of $T$.
For every $n\geqslant1$, the inequality $T\geqslant a_n^*e_{\mathcal A}a_n$ gives
\begin{equation*}
    \overline{\operatorname{ran}}(a_n^*e_{\mathcal A})
    \subseteq E\mathcal H.
\end{equation*}
In particular, $Ea_n^*=a_n^*$.
Since $E_k$ increases to $E$ in the strong-operator topology, we conclude that
\begin{equation*}
    \lim_{k\to\infty}\|E_ka_n^*-a_n^*\|_2=0
    \qquad(n\geqslant1).
\end{equation*}
This completes the proof.
\end{proof}

Applying \Cref{lem averaging} to $\{a_n\}_{n=1}^\infty$ and $\{a_n^*\}_{n=1}^\infty$ yields the following criterion.

\begin{lemma}\label{lem QN}
Suppose that the hypotheses of \Cref{lem averaging} hold and that the map
\begin{equation*}
    \Phi^\dagger(x)=\sum_{n=1}^\infty a_nxa_n^*
\end{equation*}
also preserves $\mathcal N$.
Then $a_n\in QN_{\mathcal M}(\mathcal A)''$ for every $n\geqslant1$.
\end{lemma}

\begin{proof}
Let $E_k$ be given by \Cref{lem averaging} and define
\begin{equation*}
    Q_k\xi=(E_k\xi^*)^*
    \qquad(\xi\in\mathcal H).
\end{equation*}
Then each $Q_k$ is an orthogonal projection onto an $\mathcal A$-$\mathcal A$ subbimodule finitely generated on the left, and $Q_ka_n\to a_n$ in $L^2$ for every fixed $n\geqslant 1$.
Applying \Cref{lem averaging} to the sequence $\{a_n^*\}_{n=1}^\infty$ gives orthogonal projections $P_k$ onto $\mathcal A$-$\mathcal A$ subbimodules finitely generated on the right such that $P_ka_n\to a_n$ in $L^2$ for every fixed $n\geqslant 1$.
Let
\begin{equation*}
    \mathcal H_k=\overline{\operatorname{ran}}(P_kQ_k).
\end{equation*}
Since $P_kQ_k$ commutes with both actions of $\mathcal A$, its polar decomposition gives an $\mathcal A$-$\mathcal A$ bimodule isomorphism from $\overline{\operatorname{ran}}(Q_kP_k)$ onto $\mathcal H_k$.
The former is a submodule of $Q_k\mathcal H$, while $\mathcal H_k$ is a submodule of $P_k\mathcal H$.
Consequently, $\mathcal H_k$ is finitely generated on both sides.
By \cite[Lemma~2.4(2)--(3)]{MV-14}, we have $\mathcal H_k\subseteq L^2(QN_{\mathcal M}(\mathcal A)'')$.
It follows that
\begin{equation*}
    \|P_kQ_ka_n-a_n\|_2
    \leqslant\|Q_ka_n-a_n\|_2+\|P_ka_n-a_n\|_2
    \to0.
\end{equation*}
Thus, $a_n\in L^2(QN_{\mathcal M}(\mathcal A)'')$.
Since $a_n\in\mathcal M$, we conclude that $a_n\in QN_{\mathcal M}(\mathcal A)''$.
\end{proof}

For a von Neumann subalgebra $\mathcal N\subseteq\mathcal M$, its \emph{groupoid normalizer} $GN_{\mathcal M}(\mathcal N)$ \cite[Section~1]{FSWW-10} consists of those partial isometries $v\in\mathcal M$ satisfying
\begin{equation*}
    v\mathcal Nv^*\subseteq\mathcal N,
    \qquad
    v^*\mathcal Nv\subseteq\mathcal N.
\end{equation*}
Let $GN_{\mathcal M}(\mathcal N)''$ be the von Neumann algebra generated by the groupoid normalizer.

Next we turn to the proof of \Cref{thm maximal-injective}.
For $j=1,2$, let $(\mathcal M_j,\tau_j)$ be a separable type $\mathrm{II}_1$ factor and let $\mathcal N_j\subseteq\mathcal M_j$ be a maximal injective von Neumann subalgebra.
Write $\mathcal A_j=Z(\mathcal N_j)$ and
\begin{equation*}
	\mathcal A=\mathcal A_1\otimes\mathcal A_2,
	\qquad
	\mathcal N=\mathcal N_1\otimes\mathcal N_2,
	\qquad
	\mathcal M=\mathcal M_1\otimes\mathcal M_2,
	\qquad
	\tau=\tau_1\otimes\tau_2.
\end{equation*}
By maximal injectivity and \cite[Lemma~2.7]{CFRW-10}, we have
\begin{equation}\label{equ irreducible}
	\mathcal N_j'\cap\mathcal M_j=\mathcal A_j,
	\qquad
	GN_{\mathcal M_j}(\mathcal N_j)''=\mathcal N_j.
\end{equation}
Let $S_1=\operatorname{id}\otimes\tau_2$ and $S_2=\tau_1\otimes\operatorname{id}$ be the slice maps.

The next lemma identifies the coordinate slices and the relative commutant of $\mathcal A$ in an injective intermediate algebra.
It also shows that $\mathcal A$ is quasi-regular in this algebra.

\begin{lemma}\label{lem P}
Let $\mathcal P$ be an injective von Neumann algebra with $\mathcal N\subseteq\mathcal P\subseteq\mathcal M$.
Then
\begin{equation*}
	(1)~S_j(\mathcal P)=\mathcal N_j\quad(j=1,2),
	\qquad
	(2)~\mathcal A'\cap\mathcal P=\mathcal N,
	\qquad
	(3)~\mathcal P=QN_{\mathcal P}(\mathcal A)''.
\end{equation*}
\end{lemma}

\begin{proof}
$(1)$ Since $\mathcal P$ is finite and injective, its subalgebra $\mathcal P\cap(\mathcal M_1\otimes\mathcal A_2)$ is also injective.
By $\mathcal N_1\otimes\mathcal A_2\subseteq\mathcal P\cap(\mathcal M_1\otimes\mathcal A_2)\subseteq\mathcal M_1\otimes\mathcal A_2$ and \cite[Theorem~2.5]{Fang-07}, we obtain
\begin{equation*}
    \mathcal N_1\otimes\mathcal A_2
    =\mathcal P\cap(\mathcal M_1\otimes\mathcal A_2).
\end{equation*}
Let $E_{\mathcal P}$ be the trace-preserving conditional expectation.
Since $1\otimes\mathcal N_2\subseteq\mathcal P$, bimodularity of $E_{\mathcal P}$ and \eqref{equ irreducible} give
\begin{equation*}
    E_{\mathcal P}(x\otimes1)
    \in\mathcal P\cap(\mathcal M_1\otimes\mathcal A_2)
    =\mathcal N_1\otimes\mathcal A_2
    \qquad(x\in\mathcal M_1).
\end{equation*}
It follows that
\begin{equation*}
    E_{\mathcal P}(x\otimes1)
    =E_{\mathcal N_1\otimes\mathcal A_2}(x\otimes1)
    =E_{\mathcal N_1}(x)\otimes1.
\end{equation*}
Let $y\in\mathcal P$.
For every $x\in\mathcal M_1$ with $E_{\mathcal N_1}(x)=0$, we have
\begin{equation*}
	\tau_1(x^*S_1(y))=\tau((x^*\otimes1)y)=\tau(E_{\mathcal P}(x^*\otimes1)y)=0.
\end{equation*}
Thus, $S_1(y)\in\mathcal N_1$.
Therefore, $S_1(\mathcal P)=\mathcal N_1$.
Similarly, $S_2(\mathcal P)=\mathcal N_2$.

$(2)$ Write $\mathcal Q=\mathcal A'\cap\mathcal P$ and $\mathcal Q_j=\mathcal A_j'\cap\mathcal M_j$ for $j=1,2$.
Then $\mathcal Q$ is injective and
\begin{equation*}
    \mathcal N\subseteq\mathcal Q\subseteq\mathcal Q_1\otimes\mathcal Q_2.
\end{equation*}
Represent each $\mathcal Q_j$ on $L^2(\mathcal Q_j)$.
Taking commutants gives
\begin{equation*}
    \mathcal Q_1'\otimes\mathcal Q_2'
    \subseteq\mathcal Q'
    \subseteq\mathcal N'
    =\mathcal N_1'\otimes\mathcal N_2'.
\end{equation*}
For $j=1,2$, the inclusion $\mathcal N_j\subseteq\mathcal Q_j$ is still maximal injective.
Taking commutants shows that $\mathcal N_j'$ is a minimal injective extension of $\mathcal Q_j'$.
Moreover, \eqref{equ irreducible} implies
\begin{equation*}
    \mathcal N_j'\cap\mathcal Q_j=\mathcal A_j
    \subseteq\mathcal Q_j'
    \qquad(j=1,2).
\end{equation*}
Since $\mathcal Q'$ is injective, there is a conditional expectation $E\colon\mathcal N_1'\otimes\mathcal N_2'\to\mathcal Q'$.
By \cite[Lemma~2.2]{Fang-07}, $E$ restricts to a conditional expectation from $\mathcal A_1\otimes\mathcal N_2'$ onto
\begin{equation*}
    \mathcal R=\mathcal Q'\cap(\mathcal A_1\otimes\mathcal N_2').
\end{equation*}
Thus, $\mathcal R$ is injective and $\mathcal A_1\otimes\mathcal Q_2'\subseteq\mathcal R\subseteq\mathcal A_1\otimes\mathcal N_2'$.
Since $\mathcal A_1$ is abelian and $\mathcal N_2'$ is a minimal injective extension of $\mathcal Q_2'$ with separable predual, \cite[Lemma~2.4]{Fang-07} gives
\begin{equation*}
    \mathcal R=\mathcal A_1\otimes\mathcal N_2'.
\end{equation*}
Thus, $\mathcal A_1\otimes\mathcal N_2'\subseteq\mathcal Q'$.
Similarly, $\mathcal N_1'\otimes\mathcal A_2\subseteq\mathcal Q'$.
It follows that
\begin{equation*}
    \mathcal Q'=\mathcal N_1'\otimes\mathcal N_2'=\mathcal N'.
\end{equation*}
Therefore, $\mathcal A'\cap\mathcal P=\mathcal Q=\mathcal N$.

$(3)$ Fix $u\in\mathcal U(\mathcal P)$.
Let $\{b_n\}_{n=1}^\infty\subseteq\mathcal M_2$ be an orthonormal basis of $L^2(\mathcal M_2)$.
Then
\begin{equation*}
	u=\sum_{n=1}^\infty a_n\otimes b_n,\qquad a_n=S_1((1\otimes b_n^*)u)\in\mathcal M_1.
\end{equation*}
Since $u$ is a unitary operator, we have
\begin{equation*}
	\sum_{n=1}^\infty a_n^*a_n=\sum_{n=1}^\infty a_na_n^*=1,
\end{equation*}
and
\begin{equation*}
	S_1(u^*(x\otimes1)u)=\sum_{n=1}^\infty a_n^*xa_n,
    \qquad
    S_1(u(x\otimes1)u^*)=\sum_{n=1}^\infty a_nxa_n^*.
\end{equation*}
Both maps preserve $\mathcal N_1$ by $(1)$.
Let $\mathcal R_j=QN_{\mathcal M_j}(\mathcal A_j)''$ for $j=1,2$.
By \Cref{lem QN}, every $a_n$ lies in $\mathcal R_1$, and hence $(E_{\mathcal R_1}\otimes\operatorname{id})(u)=u$.
Similarly, $(\operatorname{id}\otimes E_{\mathcal R_2})(u)=u$.
It follows that $u\in\mathcal R_1\otimes\mathcal R_2$.
Consequently, we have
\begin{equation*}
    \mathcal P\subseteq\mathcal R_1\otimes\mathcal R_2.
\end{equation*}
By \cite[Lemma~2.4(3)]{MV-14}, each $\mathcal R_j$ is generated by partial isometries $v_j$ in $\mathcal M_j$ satisfying $\mathcal A_jv_j=v_j\mathcal A_j$.
Then $\mathcal A(v_1\otimes v_2)=(v_1\otimes v_2)\mathcal A$, and hence $v_1\otimes v_2\in QN_{\mathcal M}(\mathcal A)$.
It follows that
\begin{equation*}
    \mathcal P\subseteq\mathcal R_1\otimes\mathcal R_2
    \subseteq QN_{\mathcal M}(\mathcal A)''.
\end{equation*}
By the definition of quasi-normalizer, we have $E_{\mathcal P}\bigl(QN_{\mathcal M}(\mathcal A)\bigr)\subseteq QN_{\mathcal P}(\mathcal A)$.
Since $QN_{\mathcal M}(\mathcal A)$ is a unital $*$-algebra, it is ultraweakly dense in $QN_{\mathcal M}(\mathcal A)''$.
Normality of $E_{\mathcal P}$ therefore gives
\begin{equation*}
    E_{\mathcal P}\bigl(QN_{\mathcal M}(\mathcal A)''\bigr)
    \subseteq QN_{\mathcal P}(\mathcal A)''.
\end{equation*}
Since $E_{\mathcal P}$ fixes $\mathcal P$ pointwise, we obtain
\begin{equation*}
    \mathcal P
    \subseteq E_{\mathcal P}\bigl(QN_{\mathcal M}(\mathcal A)''\bigr)
    \subseteq QN_{\mathcal P}(\mathcal A)''
    \subseteq\mathcal P.
\end{equation*}
This proves $(3)$.
\end{proof}

Now we prove the main theorem.

\begin{proof}[Proof of \Cref{thm maximal-injective}]
Let $\mathcal P$ be an injective von Neumann algebra with
\begin{equation*}
	\mathcal N\subseteq\mathcal P\subseteq\mathcal M.
\end{equation*}
It follows from \Cref{lem P}~$(3)$ that $\mathcal P=QN_{\mathcal P}(\mathcal A)''$.
By \cite[Lemma~2.4(3)]{MV-14}, $\mathcal P$ is generated by partial isometries $v$ satisfying
\begin{equation*}
    v^*v,vv^*\in\mathcal A'\cap\mathcal P,
    \qquad
    \mathcal Av=v\mathcal A.
\end{equation*}
These relations imply that $v\mathcal Nv^*$ and $v^*\mathcal Nv$ commute with $\mathcal A$.
By \Cref{lem P}~$(2)$, both are contained in $\mathcal N$.
Thus, every such $v$ belongs to $GN_{\mathcal M}(\mathcal N)$, and hence
\begin{equation*}
    \mathcal P\subseteq GN_{\mathcal M}(\mathcal N)''.
\end{equation*}
By \cite[Corollary~5.6]{FSWW-10} and \eqref{equ irreducible}, we have
\begin{equation*}
    GN_{\mathcal M}(\mathcal N)''
    =GN_{\mathcal M_1}(\mathcal N_1)''\otimes GN_{\mathcal M_2}(\mathcal N_2)''
    =\mathcal N.
\end{equation*}
Therefore, $\mathcal P=\mathcal N$, and hence $\mathcal N$ is maximal injective in $\mathcal M$.
\end{proof}


\end{document}